\documentclass[11pt,reqno]{amsart}
\usepackage[T1]{fontenc}
\usepackage{lmodern,amsmath,amssymb,amsthm,mathtools}
\usepackage[letterpaper,hmargin=.95in,vmargin=.88in]{geometry}
\usepackage[expansion=false]{microtype}
\usepackage{graphicx,tikz,xcolor,booktabs,float}
\usepackage[hidelinks]{hyperref}
\hypersetup{pdftitle={Pisier's dichotomy},pdfauthor={Dylan J. Altschuler and Konstantin Tikhomirov}}
\usepackage[font=small,labelfont=bf]{caption}

\newtheorem{theorem}{Theorem}[section]
\newtheorem{corollary}{Corollary}[section]

\theoremstyle{remark}
\newtheorem{remark}[theorem]{Remark}
\newcommand{\vol}{\operatorname{vol}}
\newcommand{\conv}{\operatorname{conv}}
\newcommand{\cN}{\mathcal N}
\newcommand{\ind}{\mathbf 1}
\newcommand{\pl}{Pr\'ekopa--Leindler}
\newcommand{\E}{\mathbb E}
\usetikzlibrary{arrows.meta,calc}
\definecolor{sea}{RGB}{12,105,122}
\definecolor{gold}{RGB}{178,68,14}
\definecolor{ink}{RGB}{28,46,70}
\definecolor{muted}{RGB}{91,109,120}
\tikzset{every picture/.style={line join=round,line cap=round,font=\small},
         edge/.style={draw=ink,line width=.68pt},
         leader/.style={draw=muted,line width=.5pt},
         guide/.style={draw=muted,line width=.55pt,densely dashed}}
\newcommand{\R}{\mathbb R}
\newcommand{\PP}{\mathbb P}
\newcommand{\eps}{\varepsilon}

\newtheorem*{remark*}{Remark}

\title{Pisier's dichotomy}
\author{Dylan J. Altschuler and Konstantin Tikhomirov}
\address{Department of Mathematics, The University of Texas at Austin}
\email{dylan.altschuler@austin.utexas.edu}

\address{Department of Mathematical Sciences, Carnegie Mellon University}
\email{ktikhomi@andrew.cmu.edu}
\date{}

\begin{document}
\raggedbottom
\begin{abstract}
This note proves that every $d$-dimensional origin-symmetric polytope with $e^{o(d)}$ facets has a central section of dimension tending to infinity which is arbitrarily close to a cube. Equivalently, every $d$-dimensional subspace of $\ell_\infty^N$ contains an almost isometric copy of $\ell_\infty^m$ with $m\to\infty$, whenever $d/\log N\to\infty$. This establishes the long-standing conjecture known as {\it Pisier's dichotomy} (1981). The argument is based on classical tools from convex geometry.

\smallskip
\noindent The proof was developed by AI. The authors only contributed exposition.
\end{abstract}
\maketitle
\vspace{-9pt}
\section{Introduction}

The cross-polytope $\conv\{\pm e_1,\pm e_2,\dots,\pm e_d\}$
is a simplest example of a high-dimensional polytope
whose $m$--dimensional central sections are all 
far (in the Hausdorff distance) from any $m$-dimensional parallelotope,
in the regime $m\to\infty$.
At the same time, the cross-polytope has exponentially many facets.
An elementary geometric form
of the seminal {\it Pisier dichotomy problem} \cite{Pi81, Na18} asks
whether the exponential facet count is the
only obstruction to having almost cubical sections in general polytopes:
\begin{equation}
\tag{Q1}\label{form:geom}
\parbox{0.82\linewidth}{\itshape
Must every $d$-dimensional origin-symmetric polytope with $e^{o(d)}$ facets have an almost cubical central section of dimension tending to infinity?}
\end{equation}

This note answers the question in the affirmative: after a linear change of coordinates, such a polytope has a central section of dimension $m$ that is sandwiched between the unit cube $[-1,1]^m$ and a $(1+o(1))$-dilate of the unit cube, with $m\to\infty$. Moreover, the outer cube can be found by taking $2m$ of the original inequalities defining the polytope. 


\subsection{Banach space setting}
Given a $d$-dimensional normed space $E = (\R^d, \|\cdot\|_E)$, how many linear functionals does it take to approximate $\|\cdot\|_E$ within a factor of two? That is, what is the smallest $N$ such that there is some collection $(f_1,\dots,f_N)$ for which
\[
 \tfrac12\|x\|_E\le\max_{i\le N}|f_i(x)|\le\|x\|_E,\qquad \forall\, x\in E?
\]
Clearly $N\ge d$, with equality for $\ell_\infty^d$. At the other extreme, $N=5^d$ always suffices. Indeed, take a $1/2$-net of the unit sphere of $E^*$ of size at most $5^d$ and approximate a norming functional for $x$ by a point of the net.
Thus, the number of facets required to approximate the unit ball of a norm can range between polynomial and exponential in the dimension.

For a fixed infinite-dimensional Banach space $X$, consider the problem of finding a subspace of small facet complexity. More precisely, minimize $N$ over all the $d$-dimensional subspaces $E$ of $X$. Pisier's dichotomy is the striking conjecture that $N$ is always extremal: it is either \emph{exactly $d$ for every $d$} or \emph{exponential in $d$}. Which of the two occurs turns out to be determined by the {\it cotype} property, which controls the behavior of random sums in $X$.

A Banach space $X$ is said to have \emph{finite cotype} if for some $2\le q<\infty$ and some univeral constant $M<\infty$, for every
$m\geq 1$, all $x_1,\ldots,x_m\in X$ satisfy
\begin{equation}\label{eq:cotype}
 \Big(\sum_{j=1}^m\|x_j\|^q\Big)^{1/q}
 \le M\Big(\E\Big\|\sum_{j=1}^m\sigma_j x_j\Big\|^2\Big)^{1/2},
\end{equation}
where the $\sigma_j$ are independent uniform signs. For a linear embedding $T:\ell_\infty^m\to X$ of distortion $D=\|T\|\|T^{-1}\|$, applying \eqref{eq:cotype} to $x_j=Te_j$ gives $m^{1/q}\le MD$. Thus, if $X$ has cotype $q$, then every linear embedding of $\ell_\infty^m$ into $X$ has distortion at least of order $m^{1/q}$. A celebrated theorem of Maurey and Pisier \cite{MP} gives a qualitative converse: if $X$ is not of finite cotype, it contains almost isometric copies of
$\ell_\infty^m$ for every $m$. In particular, for every $d$ there exists a $d$-dimensional subspace of $X$ whose norm can be approximated arbitrarily well by just $d$ linear functionals.
Pisier's dichotomy conjectures that finite cotype forces the opposite extreme.
\begin{equation}
\tag{Q2}\label{form:cotype}
\parbox{0.82\linewidth}{\itshape
Assuming $X$ has finite cotype, does every $d$-dimensional subspace of $X$
require at least $e^{\Omega(d)}$ linear functionals to approximate its norm to within constant distortion?}
\end{equation}

The connection between the geometric and the functional analytic versions of this conjecture is most clear through a third, finite-dimensional formulation, which is the canonical statement of Pisier's dichotomy \cite[p.~V.10]{Pi81}. 
\begin{equation}
\tag{Q3}\label{form:finite}
\parbox{0.82\linewidth}{\itshape
Must every $d$-dimensional subspace of $\ell_\infty^N$
contain an almost isometric copy of $\ell_\infty^m$
with $m\to\infty$, whenever $d/\log N\to\infty$?
}
\end{equation}
The equivalence of this with the geometric formulation follows by identifying normed spaces with their unit balls. For the connection with cotype, suppose that a $d$-dimensional subspace
of $X$ admits a constant distortion embedding into
$\ell_\infty^N$ with $N=e^{o(d)}$. An affirmative answer to the above question would then force $X$ to contain copies of $\ell_\infty^m$ of uniformly bounded distortion for arbitrarily large $m$, precluding finite cotype.

Our main result is the affirmation of Pisier's conjectured dichotomy \cite[Conjectures~4--5]{Pi81}.

\begin{theorem}[Pisier's dichotomy]\label{thm:pisier}
Every real Banach space $X$ satisfies exactly one of the following.
\begin{enumerate}\renewcommand{\labelenumi}{\textup{(\roman{enumi})}}
\item $X$ contains copies of $\ell_\infty^m$ of uniformly bounded distortion for every $m$.
\item For every $D\ge1$ there exists $c(X,D)>0$ such that if a $d$-dimensional subspace of $X$ embeds linearly into $\ell_\infty^N$ with distortion at most $D$, then $\log(2N)\ge c(X,D)d$.
\end{enumerate}
\end{theorem}

\begin{remark}[No intermediate growth]
Fix an infinite-dimensional Banach space $X$ and a target distortion $D>1$.
Let $N$ be the least integer such that some $d$-dimensional subspace of $X$
embeds linearly into $\ell_\infty^N$ with distortion at most $D$.
In case \textup{(i)}, the Maurey--Pisier theorem gives $N=d$ for every $d$,
corresponding to $d$ functionals or $2d$ facets.
In case \textup{(ii)}, $N=e^{\Omega_{X,D}(d)}$.
\end{remark}

\subsection{A quantitative estimate}
We deduce Theorem~\ref{thm:pisier} from a quantitative resolution of the finite-dimensional formulation of Pisier's dichotomy \eqref{form:finite}. Specifically, given a $d$-dimensional subspace of $\ell_\infty^N$, how large a nearly isometric copy of $\ell_\infty^m$ can we guarantee as a function of $d$ and $N$? For simplicity of exposition, here we obtain suboptimal 
guarantees sufficient to derive Pisier's dichotomy rather than pursuing the optimal dependence.

\begin{theorem}[Main technical estimate]\label{thm:cube}
Let $P=\{x\in\R^d:|f_i(x)|\le1,\ 1\le i\le N\}$ be bounded, where $f_i$'s are linear functionals. For every $0<\eps\le1$ there are a subspace $H$ of dimension
\[
 m\ge c\eps\left(\frac{d}{\log(4N)}\right)^{1/4}
\]
and $m$ indices $i_1,\ldots,i_m$ such that the inequalities $|f_{i_j}|\le1$ on $H$ define a parallelotope $Q$ satisfying
\[
 (1+\eps)^{-1}Q\subseteq P\cap H\subseteq Q.
\]
Here $c>0$ is an absolute constant.
\end{theorem}

If $r=d/\log(4N)\to\infty$, however slowly, then $\eps=r^{-1/8}$ gives $m\ge cr^{1/8}\to\infty$ in \eqref{form:finite}. From the other side, the previously described standard net argument embeds $\ell_2^d$ into $\ell_\infty^{5^d}$ with distortion at most two.
Considering the image of $\ell_2^d$ in $\ell_\infty^{5^d}$,
any copy of $\ell_\infty^m$ of distortion $D$ in the image satisfies $m\le4D^2$, by \eqref{eq:cotype} in $\ell_2^d$ with $q=2$ and $M=1$. 

Let us briefly observe that Theorem~\ref{thm:pisier} follows from the technical estimate.

\begin{proof}[Proof of Theorem~\ref{thm:pisier}]
If \textup{(i)} holds, then \textup{(ii)} fails with $N=d$. Conversely, suppose \textup{(ii)} fails. For some fixed $D$ we can find $d$-dimensional $E\subseteq X$ with $d/\log(2N)$ arbitrarily large and a linear embedding $T:E\to\ell_\infty^N$ satisfying
\[
 D^{-1}\|x\|_E\le \|Tx\|_\infty\le \|x\|_E.
\]
Thus $P=\{x\in E:\|Tx\|_\infty\le1\}$ satisfies $B_E\subseteq P\subseteq DB_E$. Theorem~\ref{thm:cube} with $\eps=1$ gives
\[
 (2D)^{-1}Q\subseteq D^{-1}(P\cap H)\subseteq B_E\cap H\subseteq P\cap H\subseteq Q.
\]
Since $Q$ is a linear image of $[-1,1]^m$ and $m$ can be arbitrarily large, this proves \textup{(i)}.
\end{proof}

In particular, if $X$ has cotype $q<\infty$ with a constant $M$, then $m^{1/q}\le2DM$. Thus the quantitative form of \textup{(ii)} furnished by our proof is $\log(4N)\ge c^4(2DM)^{-4q}d$.

\begin{remark}
The central section in Theorem~\ref{thm:cube} exhibits the same extremal disparity between facet and vertex complexity as the cube: $2m$ facets (corresponding to original inequalities defining $P$) approximate $P\cap H$ within a factor of $1+\eps$, while writing $P\cap H$ as a convex hull, even up to an approximation factor of two, requires $\exp(\Omega(m))$ points. 
\end{remark}

\subsection{Metric universality}

We conclude with an application to a classical problem in metric geometry. A Banach space $X$  is said to be \textit{finitarily universal} if it admits embeddings of
all finite metric spaces with distortion bounded by a constant
depending only on $X$. The problem of determining which spaces are finitarily universal \cite{MN08,Na18}, as well as a number of quantitative variants (see, e.g., \cite{ADTT25, AT25, JLS87, Mat92}), forms a core line of research common to metric geometry, combinatorics, and functional analysis. The following universality question is another equivalent formulation of Pisier's dichotomy and was one of the original motivations for the conjecture (see \cite[Question~6]{Na18} for further discussion).

\begin{equation}
\tag{Q4}\label{form:universality}
\parbox{0.82\linewidth}{\itshape
For each $N$, let $E_N$ be an arbitrary linear subspace of $\ell_\infty^N$. Must $(\bigoplus_{N=1}^\infty E_N)_2$ be finitarily universal if
\[
 \limsup_{N\to\infty}\frac{\dim E_N}{\log N}=\infty\,?
\]
}
\end{equation}

The hypothesis in \eqref{form:universality} is sharp. Indeed, for any prescribed dimensions $d_N=O(\log N)$, one can choose $d_N$-dimensional subspaces $E_N\subseteq\ell_\infty^N$ whose $\ell_2$-direct sum is isomorphic to a Hilbert space and hence is not finitarily universal; see \cite[p.~767]{Na18}.

\begin{corollary}[Metric universality]\label{cor:universal}
    The answer to \eqref{form:universality} is affirmative. In fact, for every $n$ and $\eps>0$, a single summand $E_N$ (for sufficiently large $N$) admits embeddings of all $n$-point metric spaces with distortion $1+\eps$.
\end{corollary}

\begin{proof}
By Theorem~\ref{thm:cube}, some
$E_N$ contains a $(1+\eps)$-isomorphic copy of $\ell_\infty^n$,
and every $n$-point metric space $(F,\rho)$ embeds isometrically
into $\ell_\infty^F$ via $x\mapsto(\rho(x,y))_{y\in F}$.
\end{proof}

\subsection{Earlier work}

Several earlier results in literature
led to a significant progress regarding both qualitative
and quantitative versions of Pisier's dichotomy problem.

\medskip

\noindent {\it Pisier \cite{Pi81}.}
If $X^*$ has type $p>1$, the Maurey empirical method
gives Theorem~\ref{thm:pisier}\textup{(ii)} for every fixed $D\ge1$
\cite
{Pi81}.
More specifically, for $E\subseteq X$ as in \textup{(ii)}, duality gives $B_{E^*}\subseteq\conv\{\pm f_i:i\le N\}$ with $\|f_i\|_{E^*}\le D$.
As a quotient of $X^*$, $E^*$ inherits type $p$.
The Maurey empirical method then is used to show that
$B_{E^*}$ can be covered by at most $(2N)^C$ copies of $\frac{1}{2}\,B_{E^*}$,
implying the result\footnote{As is discussed further, a covering argument
(of another kind) plays a central role in the present paper as well.}.
The argument above was further used in 
\cite[p.~V.5]{Pi81} to deduce \textup{(ii)} whenever a Banach space $X$ 
has cotype two.
Moreover, if $X$ has a cotype $q>2$ with a finite constant $M$, 
\cite[Theorem~6]{Pi81} asserts that
$\log(2N)=\Omega_{q,M}\big(d/(\log(2d))^q\big)$. 
Via the Maurey--Pisier characterization of finite cotype,
this implies that for any growing sequences $(d_n)$, $(N_n)$ satisfying
$d_n\ge(\log N_n)^{1+\delta}$ for a fixed $\delta>0$,
there is a diverging sequence of integers $(m_n)$
such that
any $d_n$--dimensional subspace of $\ell_\infty^{N_n}$
contains a further $m_n$--dimensional subspace $2$--isomorphic
to $\ell_\infty^{m_n}$, $n\geq 1$.
It is important to note that the above results are qualitative in nature
and to not provide an explicit choice of $m_n$ as a function of $N_n$, $d_n$.

\medskip

\noindent {\it Bourgain \cite{Bo} and Schechtman--Tomczak-Jaegermann \cite{STJ20}.}
Bourgain \cite[Proposition~8]{Bo} showed that every $d$-dimensional subspace $E\subseteq\ell_\infty^N$ contains a $2$-isomorphic copy of $\ell_\infty^m$ with $m=\Omega(\sqrt d\,\alpha^2/\log(1/\alpha))$, where $\alpha=\log d/\log N$ for $d\ge2$.
Further, Schechtman and Tomczak-Jaeger\-mann \cite[Theorem~1]{STJ20} obtained the bound $m=\Omega(\sqrt d/(\log N\log\log N))$.
Both estimates hold at any fixed distortion $1+\eps>1$, with constants depending 
only on $\eps$.
The proofs in \cite{Bo,STJ20} rely on
the following property:
given an arbitrary $d$--dimensional subspace $E$ of $\ell_\infty^N$,
there exist $n=\Omega(d)$ vectors $x_i\in E$ with
\[
 \|x_i\|_\infty=\Omega(1)\quad (i\le n),\qquad
 \sum_{i=1}^n |x_i(j)|^2\le1\quad (j\le N),
\]
with universal implicit constants.
Both \cite{Bo,STJ20} derive this property from
a result of Tomczak-Jaegermann \cite{TJ79}
dealing with approximations of the $2$-summing norm of linear operators;
an alternative proof based on the Dvoretzky--Rogers lemma is given in
\cite[Remark 1]{STJ20}.
The basis vectors of the resulting copy of $\ell_\infty^m$
have the form $u_r=\sum_{i\in I_r}\varepsilon_i x_i$,
$\varepsilon_i\in\{-1,1\}$, $1\leq r\leq m$,
where the \(I_r\) are appropriately chosen pairwise disjoint
index sets.

\medskip

\noindent {\it Mankiewicz and Szarek \cite{MS94}.} 
It is shown in
\cite[Proposition~4.1]{MS94} 
that the Pisier dichotomy holds in the average case,
reaching the conjectured threshold $d/\log N\to\infty$,
and with quantitative bound
$$m=\Omega(\min\{\sqrt d,d/\log N\}).$$
More precisely, given a uniform random $d$--dimensional
subspace $E\subseteq\ell_\infty^N$
(with randomness given by the Haar measure on the Grassmannian),
with high probability $E$ contains a $2$--isomorphic
copy of $\ell_\infty^m$, with $m$ having the stated asymptotics.

\section{Proof of Theorem~\ref{thm:cube}}\label{sec:proof}

\subsection{Preliminaries}
Write $\|x\|_P=\max_{i\le N}|f_i(x)|$ and let $|x|$ denote the Euclidean norm.
For $G\sim N(0,I_d)$, write $\gamma(A)=\PP\{G\in A\}=\int_A\phi(x)\,dx$, where $\phi$ is the standard Gaussian density.
Let $\cN(K,L)$ denote the least number of translates of $L$ needed to cover $K$. We will use summation notation for sets to denote Minkowski sums; for example, $\sum_j[-u_j,u_j]$ is a zonotope.

\begin{theorem}[Pisier's regular ellipsoid theorem {\cite[Corollary~0.2, $p=1$]{Pi89}}]\label{thm:ellipsoid}
For every origin-symmetric convex body $P\subset\R^d$ there is a centered ellipsoid $\mathcal E$ such that
\[
 \max\{\cN(P,t\mathcal E),\cN(\mathcal E,tP)\}\le e^{Kd/t}\qquad(t\ge K),
\]
where $K\ge1$ is an absolute constant.
\end{theorem}

\begin{theorem}[\pl{} inequality {\cite[Theorem~7.1]{Ga02}}]\label{thm:pl}
If nonnegative integrable functions $a,b,h$ on $\R^d$ satisfy $h((x+y)/2)\ge\sqrt{a(x)b(y)}$ for all $x,y\in\R^d$, then
\[
 \int_{\R^d}h\ge\Big(\int_{\R^d}a\Big)^{1/2}\Big(\int_{\R^d}b\Big)^{1/2}.
\]
\end{theorem}

\subsection{Idea of the proof}
We seek vectors $u_1,\ldots,u_m$ generating the desired linear image $Z=\sum_j[-u_j,u_j]$ of the cube. For $Z$ to be an inner approximation, it suffices that all signed sums of the $u_j$'s lie in $P$. For the outer approximation, we want each $u_j$ to have $P$-norm nearly one. Indeed, suppose that for each $i$ we have $g_i(u_i)>0.99$ for some $g_i\in\{f_1,\ldots,f_N\}$. Then $\sum_{j\ne i}|g_i(u_j)|<0.01$, so that $Z \subset \cap_i\{|g_i|\le1\} \subset Z/0.98$. Indeed, whenever $|b_i|=\max_j|b_j|$,
\[
 \Big|g_i\Big(\sum_j b_j u_j\Big)\Big|\ge0.98|b_i|.
\]

We build $Z$ one segment at a time. Given two translates $x+Z$ and $y+Z$ of the current zonotope inside $P$, taking their convex hull adds one more segment to $Z$. Writing $w=(x+y)/2$ and $v=(x-y)/2$, we have
\begin{equation}\label{eq:hull}
 \conv\big((x+Z)\cup(y+Z)\big)
 =w+Z+[-v,v]\subseteq P.
\end{equation}

The difficulty is iteration. Even if the current zonotope admits
many translates inside $P$, adding a single segment may leave us with few admissible translates, stopping further progress. We hence seek to show many pairs of admissible centers with different midpoints $w$ but (approximately) the \emph{same} half-difference $v$, ensuring that the enlarged zonotope itself admits many translates.

\begin{figure}[H]
\centering
\begin{tikzpicture}[
  host/.style={edge,fill=ink!2},
  hull/.style={draw=sea,line width=.8pt,fill=sea!9},
  copy/.style={draw=gold,line width=1.65pt},
  generator/.style={draw=ink,line width=.75pt,-{Stealth[length=1.8mm]}},
  every node/.style={text=ink,inner sep=2pt}]
\foreach \a in {0,7.25}{
  \begin{scope}[shift={(\a,0)}]
    \path[host] (-3.05,-.83)--(-.53,-1.67)--(.53,-1.67)--(3.05,-.83)
              --(3.05,.83)--(.53,1.67)--(-.53,1.67)--(-3.05,.83)--cycle;
    \node at (-2.67,.64) {$P$};
  \end{scope}
}
\path[hull] (-.98,-1.52) rectangle (.98,1.52);
\foreach \y in {-1.52,1.52}{
  \draw[copy] (-.98,\y)--(.98,\y);
  \fill[ink] (0,\y) circle (1.5pt);
}
\draw[guide] (0,-1.52)--(0,0);
\draw[generator] (0,0)--(0,1.52) node[midway,right=1pt] {$v_0$};
\fill[ink] (0,0) circle (1.5pt) node[left=1.6pt] {$0$};
\begin{scope}[shift={(7.25,0)}]
  \foreach \a in {-1.24,1.24}{
    \path[hull] (\a-.98,-.85) rectangle (\a+.98,.85);
  }
  \draw[sea,densely dashed,line width=.65pt] (-1.24,0)--(1.24,0);
  \foreach \a/\i in {-1.24/1,1.24/2}{
    \begin{scope}[shift={(\a,0)}]
      \draw[copy] (-.98,.85)--(.98,.85) (-.98,-.85)--(.98,-.85);
      \draw[guide] (0,-.85)--(0,0);
      \draw[generator] (0,0)--(0,.85) node[midway,right=1pt] {$v$};
      \fill[ink] (0,.85) circle (1.5pt) node[above=1.2pt] {$x_{\i}$};
      \fill[ink] (0,-.85) circle (1.5pt) node[below=1.2pt] {$y_{\i}$};
      \fill[ink] (0,0) circle (1.5pt) node[below left=1.0pt] {$w_{\i}$};
    \end{scope}
  }
\end{scope}
\end{tikzpicture}
\caption{The bold horizontal segments are translates of $Z$. Many translates of $Z$ fit within $P$, so the current iteration will succeed. However, on the left,
$Z+[-v_0,v_0]$ fits in $P$ only at the origin. On the right, both pairs of translates have the same half-difference $v$, so every centering in $[w_1,w_2]$ of $P$ is admissible by convexity. The next iteration will fail on the left and succeed on the right}
\label{fig:iteration}
\end{figure}
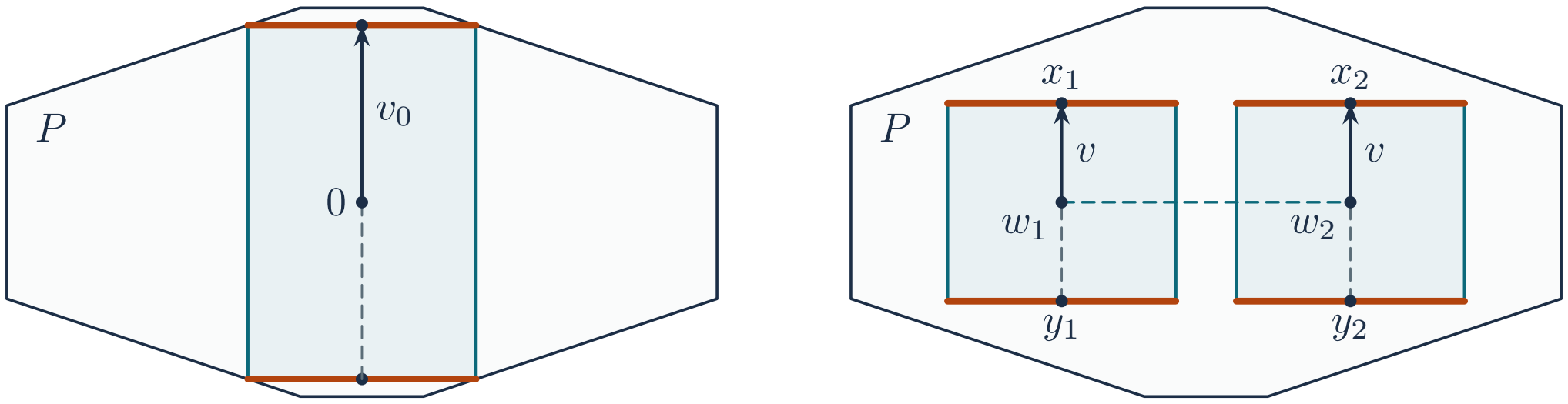

Let $L$ be the set of admissible centers. The plan is to track $\gamma(L)$ and bound it from below, showing that the set of admissible centers does not shrink too much as we iterate. Initially $L=P$. Pisier's theorem allows us
to choose coordinates in which
\[
 \gamma((1-\eps/8)P)\le e^{-c\eps d}\gamma(P).
\]
Thus, we can afford to lose an exponential factor in the
measure of $L$ while still having at least
half its Gaussian mass outside $(1-\eps/8)P$. By pigeonholing and symmetry,
there is some $f_i$ for which
\[
 A=\{x\in L:f_i(x)\ge1-\eps/8\},\qquad
 \gamma(A)\ge\frac{\gamma(L)}{4N}.
\]
Any pair $x\in A$, $y\in-A$ satisfies $f_i(v)\ge1-\eps/8$, and the corresponding midpoint $w$ is a candidate center for the next iteration.

It remains to find many distinct midpoints $w$ whose corresponding $v$ are approximately the same. The idea is to round $v$ to a small net and apply the pigeonhole principle. Note the competing tensions that we need $\|v\|_P$ close to one for the outer approximation and $|v|$ small so that Pisier's theorem supplies such a net.

Let $W$ be the set of midpoints obtained by additionally
requiring $|v|\le2\sqrt{\log(4N)}$. Then for all $x\in A$ and $y\in-A$,
\[
 \sqrt{\phi(x)\phi(y)}
 =\phi(w)e^{-|v|^2/2}
 \le\phi(w)\big(\ind_W(w)+(4N)^{-2}\ind_L(w)\big),
\]
and hence \pl{} readily gives a lower bound on the mass of midpoints with small $\ell_2$-norm:
\[
 \gamma(W)\ge\gamma(A)-(4N)^{-2}\gamma(L)
 \ge\tfrac12\gamma(A)\ge\frac{\gamma(L)}{8N}.
\]

This gives many candidate centers for the next iteration. It remains to ensure that many of them admit translates of the same enlarged zonotope (i.e., have the same $v$). Set $s=(\log(4N)/d)^{1/4}$. Pisier's
theorem gives an $s$-net of $2\sqrt{\log(4N)}B_2^d$ in
$\|\cdot\|_P$ of size at most $e^{O(sd)}$. Replacing $v$
in \eqref{eq:hull} by the nearest net point $z$  increases the dilation factor of $P$ by at most $s$. By the pigeonhole principle, there is a set of midpoints with Gaussian measure at least $e^{-O(sd)}\gamma(W)$ which give rise to the same enlarged zonotope $Z+[-z,z]$.

Each step in the construction of $Z$ therefore increases the dilation factor of $P$ by at most $s$ and decreases $\log\gamma(L)$ by at most $O(sd)$. Since we can afford losses of order $\eps$ and $\eps d$, respectively, we can perform order $\eps/s$
steps before rescaling the final zonotope to fit inside $P$. Crucially, $s\to0$ whenever $d/\log N\to\infty$, allowing
us to take $\eps\to0$ and $m\to\infty$ simultaneously.

This concludes the sketch. We now communicate the AI-discovered proof.

\subsection{Choosing coordinates}
Put $B=\sqrt d\,B_2^d$ and apply an appropriate linear transformation to $P$ so that the ellipsoid $\mathcal E$ of Theorem~\ref{thm:ellipsoid} is $B/(16K)$. Applying the theorem at scales $8K$ and $t/(16K)$, respectively, gives
\begin{equation}\label{eq:cover}
 \cN(P,B/2)\le e^{d/8},\qquad
 \cN(B,tP)\le e^{Cd/t}\quad(t\ge C),\qquad C=16K^2.
\end{equation}

We first deduce from the covering of $P$ in \eqref{eq:cover} that
\begin{equation}\label{eq:shrink}
 \gamma(rP)\le e^{-(1-r)d/2}\gamma(P)\qquad(0<r<1).
\end{equation}
Indeed, for some $a$ the set $D=P\cap(a+B/2)$ has volume at least $e^{-d/8}\vol(P)$.
Since $(D-D)/2\subseteq P\cap(B/2)$,
Theorem~\ref{thm:pl} applied to the indicators of $D$, $-D$ and $P\cap(B/2)$ gives $\vol(P\cap(B/2))\ge\vol(D)$ (alternatively, one can simply apply the Brunn--Minkowski inequality).
Thus if $X$ is uniform on $P$, then $Y=e^{-|X|^2/2}$ satisfies
$\E Y\ge e^{-d/8}\PP\{|X|\le\sqrt d/2\}\ge e^{-d/4}$.
Changing variables and using the concavity of $u\mapsto u^{r^2}$, we obtain
\[
 \frac{\gamma(rP)}{\gamma(P)}
 =r^d\frac{\E Y^{r^2}}{\E Y}
 \le r^d(\E Y)^{r^2-1}
 \le \exp\!\left(d\log r+\frac{1-r^2}{4}d\right)
 \le e^{-(1-r)d/2},
\]
where we used $\log r\le r-1$ and $1-r^2\le2(1-r)$.

For the second covering, put $k=\log(4N)$. Since $2\sqrt k\,B_2^d=2\sqrt{k/d}\,B$, we have
\[
 \frac1d\log\cN(2\sqrt k\,B_2^d,\rho P)
 =\frac1d\log\cN\Big(B,\frac{\rho}{2\sqrt{k/d}}P\Big)
 \le \frac{2C\sqrt{k/d}}{\rho}
 \qquad\big(\rho\ge 2C\sqrt{k/d}\big).
\]
We choose $\rho=s=(k/d)^{1/4}$ so that the rounding error $\rho$ and the bound on $d^{-1}\log\cN$ are of the same order. Provided $2Cs\le1$, this gives a set $\mathcal T\subset\R^d$ with
\begin{equation}\label{eq:net}
 2\sqrt k\,B_2^d\subseteq\bigcup_{z\in\mathcal T}(z+sP),
 \qquad |\mathcal T|\le e^{2Csd}.
\end{equation}

\subsection{The induction}
Set
\[
 \tau=\eps/8,\qquad C_0=2C+2,\qquad
 m=\Big\lfloor\frac{\tau}{4C_0s}\Big\rfloor.
\]
If $\tau/(4C_0s)<2$, a line suffices, since on any line the most restrictive pair of inequalities cuts out the entire section. Otherwise $m\ge2$, $2Cs\le1$ and $sd\ge s^4d=k$.

Given $z_1,\ldots,z_j\in\R^d$, write
\[
 Z_j=\sum_{\ell=1}^j[-z_\ell,z_\ell],\qquad
 L_j=\{a\in\R^d:a+Z_j\subseteq(1+js)P\}.
\]
Here, as before, $[-z,z]=\{tz:|t|\le1\}$ and the sum is a Minkowski sum. Each $L_j$ is compact and convex, and is symmetric since both $P$ and $Z_j$ are symmetric.
Starting with $Z_0=\{0\}$ and $L_0=P$, we aim to 
inductively choose $z_j$ and $g_j\in\{f_1,\ldots,f_N\}$ so that
\begin{equation}\label{eq:ind}
 g_j(z_j)\ge1-\tau-s,\qquad
 \gamma(L_j)\ge e^{-C_0sd}\gamma(L_{j-1})
 \qquad (1\le j\le m).
\end{equation}

\smallskip
\noindent\emph{Choosing a pair of opposite caps.}
Suppose we managed to complete $j<m$ steps
satisfying the above. By \eqref{eq:ind} and \eqref{eq:shrink},
\[
 \gamma(L_j)\ge e^{-C_0jsd}\gamma(P)
 \ge e^{-\tau d/4}\gamma(P)\ge2\gamma((1-\tau)P),
\]
where $\tau d/4\ge C_0msd\ge\log 2$. Hence
$\gamma(L_j\setminus(1-\tau)P)\ge\gamma(L_j)/2$.
This set is covered by the $2N$ caps $L_j\cap\{\pm f_i\ge1-\tau\}$. Opposite caps have equal measure by symmetry, so for some $f\in\{f_1,\ldots,f_N\}$,
\begin{equation}\label{eq:cap}
 A=L_j\cap\{f\ge1-\tau\},\qquad
 \gamma(A)\ge\frac{\gamma(L_j)}{4N}=e^{-k}\gamma(L_j).
\end{equation}

\smallskip
\noindent\emph{Short half-differences.}
For any $x\in A$ and $y\in-A$, write $w=w(x,y)=(x+y)/2$ and $v=v(x,y)=(x-y)/2$. Then $w\in L_j$ by convexity and $f(v)\ge1-\tau$.
Consider the compact set
\[
 W=\big\{w(x,y):\;x\in A,\ y\in-A,\ |v(x,y)|\le 2\sqrt k\big\}.
\]
The identity $|x|^2+|y|^2=2|w|^2+2|v|^2$ gives for every choice of $x\in A,\ y\in-A$:
\[
 \sqrt{\phi(x)\phi(y)}
 =\phi(w)e^{-|v|^2/2}
 \le\phi(w)\big(\ind_W(w)+e^{-2k}\ind_{L_j}(w)\big).
\]
Indeed, if $|v|\le2\sqrt k$, then $w\in W$, and otherwise $e^{-|v|^2/2}\le e^{-2k}$.
Thus the hypothesis of Theorem~\ref{thm:pl} holds for
$a=\phi\ind_A$, $b=\phi\ind_{-A}$ and $h=\phi(\ind_W+e^{-2k}\ind_{L_j})$, since the product $a(x)b(y)$ vanishes outside $A\times(-A)$. We conclude that
\[
 \gamma(W)\ge\sqrt{\gamma(A)\gamma(-A)}-e^{-2k}\gamma(L_j)
 \ge(1-e^{-k})\gamma(A)\ge\tfrac12\gamma(A),
\]
using \eqref{eq:cap} in the second inequality.

\smallskip
\noindent\emph{Choosing a common segment.}
In this paragraph, we complete the induction step by constructing
the vector $z_{j+1}$ and the set $L_{j+1}$ satisfying \eqref{eq:ind}.
For any $w=w(x,y)\in W$, let $v=v(x,y)$ be as above with $|v|\le2\sqrt k$. By \eqref{eq:net} there is a $z\in\mathcal T$ with $\|z-v\|_P\le s$. Then $f(z)\ge f(v)-s\ge1-\tau-s$. Also, since $w\pm v\in L_j$,
\[
 w\pm z+Z_j\subseteq w\pm v+Z_j+sP\subseteq(1+(j+1)s)P.
\]
Taking the convex hull of these two translates of $w+Z_j$ gives $w\in L_{j+1}(z)$, where
\[
 L_{j+1}(z)=\{a:a+Z_j+[-z,z]\subseteq(1+(j+1)s)P\}.
\]
Thus the sets $L_{j+1}(z)$ with $z\in\mathcal T$ and $f(z)\ge1-\tau-s$ cover $W$. For some such $z$,
\[
 \gamma(L_{j+1}(z))\ge\frac{\gamma(W)}{|\mathcal T|}
 \ge\tfrac12 e^{-k-2Csd}\gamma(L_j)\ge e^{-C_0sd}\gamma(L_j),
\]
since $sd\ge k\ge\log 2$. Taking $z_{j+1}=z$, $g_{j+1}=f$,
and $L_{j+1}=L_{j+1}(z)$ proves \eqref{eq:ind} for $j+1$, completing the induction.

\subsection{From the zonotope to the section}
Since $\gamma(L_m)>0$ and $L_m$ is convex and symmetric, $0\in L_m$. Thus $Z_m\subseteq(1+ms)P$. Set $u_j=z_j/(1+ms)$ and
define linear operator $U:\R^m\to\R^d$ by $Ub=\sum_j b_j u_j$. We have
\[
 Z=\frac{1}{1+ms}Z_m=U([-1,1]^m)\subseteq P,\qquad
 g_j(u_j)\ge\frac{1-\tau-s}{1+ms}\ge1-2\tau=1-\eps/4,
\]
where $(m+1)s\le2ms\le\tau$.
Maximizing $g_j$ over vertices of $Z$ gives 
$\sum_\ell|g_j(u_\ell)|\le1$. Thus for any coefficient
vector $b$ with $|b_j|=\|b\|_\infty$,
\begin{equation}\label{eq:last}
 |g_j(Ub)|\ge\Big(g_j(u_j)-\sum_{\ell\ne j}|g_j(u_\ell)|\Big)\|b\|_\infty
 \ge(1-\eps/2)\|b\|_\infty.
\end{equation}
Consequently $U$ is injective.
Define $H=U(\R^m)$, and let $Q\subset \R^d$ be the preimage of $[-1,1]^m$
with respect to the mapping $x\in H\mapsto(g_j(x))_{j=1}^m$.
The preimage $Q$ is a parallelotope cut out by $m$ distinct pairs of the original inequalities. For $Ub\in Q$, \eqref{eq:last} gives $(1-\eps/2)\|b\|_\infty\le1$. Hence
\[
 (1+\eps)^{-1}Q\subseteq(1-\eps/2)Q\subseteq Z\subseteq P\cap H\subseteq Q,
\]
since $0<\eps\le1$. Finally $m\ge\tau/(8C_0s)$, proving the theorem with $c=1/(64C_0)$.\qed

\subsection*{Acknowledgments}
The proofs were AI generated with some negligible human input.

\end{document}